\documentclass[10pt]{amsart}

\usepackage{amsfonts,amssymb,amsmath,amscd,amstext}
\usepackage[colorlinks=true,linkcolor=blue,citecolor=red]{hyperref}
\usepackage[utf8]{inputenc}

\usepackage{tikz}

\usepackage{color}
\definecolor{grey}{rgb}{.7,.7,.7}

\renewcommand{\le}{\leqslant}
\renewcommand{\ge}{\geqslant}
\newcommand{\ptl}{\partial}
\newcommand{\rr}{{\mathbb{R}}}

\newcommand{\hh}{{\mathcal{H}}}

\newcommand{\G}{\mathcal{G}}

\newcommand{\norm}[1]{\left\lVert#1\right\rVert}

\newcommand{\vv}{\mathcal{V}}
\newcommand{\pp}{\mathcal{P}}
\newcommand{\nn}{\mathbb{N}}

\newcommand{\Sg}{\Sigma}
\newcommand{\sg}{\sigma}

\newcommand{\Om}{\Omega}
\newcommand{\eps}{\varepsilon}
\newcommand{\ga}{\gamma}

\newcommand{\de}{\delta}

\DeclareMathOperator{\ric}{Ric}

\DeclareMathOperator{\graph}{graph}

\newtheorem{theorem}{Theorem}[section]
\newtheorem{proposition}[theorem]{Proposition}
\newtheorem{lemma}[theorem]{Lemma}
\newtheorem{corollary}[theorem]{Corollary}

\theoremstyle{definition}

\newtheorem{remark}[theorem]{Remark}

\theoremstyle{remark}

\numberwithin{equation}{section}

\begin{document}
\title{the isoperimetric foliation of asymptotically cylindrical manifolds}

\author[S.~Vernadakis]{Efstratios Vernadakis}


\date{}

\begin{abstract}
In an asymptotically cylindrical Riemannian manifold,
isoperimetric hypersurfaces form a unique foliation
outside a compact set.
\end{abstract}


\maketitle


\thispagestyle{empty}

\bibliographystyle{amsplain}

\section{introduction}

Canonical CMC foliations were constructed locally around
nondegenerate scalar-curvature critical points \cite{Ye1991}
and at infinity in asymptotically Schwarzschild manifolds
\cite{HuiskenYau1996}. 
Subsequent work further developed the existence and uniqueness
theory in asymptotically flat and asymptotically hyperbolic
settings \cite{QingTian2007,Huang2010,Nerz2015,
NevesTian2009,MazzeoPacard2011,Ambrozio2015}.

Several exact geometric models, including Schwarzschild-type
manifolds and Riemannian cones, admit explicit families of
isoperimetric regions
\cite{BrayMorgan2002,CorvinoGerekGreenbergKrummel2007,BrendleEichmair2013,MorganRitore2002}.

Beyond these exact models, large-volume isoperimetric foliations
have been established in asymptotically Schwarzschild manifolds \cite{MR3127063}. For certain compact perturbations of Schwarzschild--anti-de Sitter
manifolds, large coordinate spheres are uniquely isoperimetric
\cite{Chodosh2016}. Related characterizations have been obtained under asymptotically conical,
asymptotically hyperbolic, and more general asymptotically flat
hypotheses
\cite{ChodoshEichmairVolkmann2017,ChodoshEichmairShiZhu2019,ChodoshEichmairShiYu2021}.

In cylindrical settings, the large-volume isoperimetric
problem has a different structure. In Riemannian cylinders, sufficiently
large isoperimetric regions are slabs \cite{du-st}, while
in products of compact manifolds with
Euclidean spaces they are products with Euclidean balls
\cite{rv2}. The slab characterization extends to cylinders
with density on the compact factor \cite{Castro2022}.

Related results for cylindrically bounded convex bodies
were obtained in \cite{MR3385175}, and extended to
unbounded convex bodies without boundary regularity
assumptions in \cite{LeonardiRitoreVernadakis2022}. 
The isoperimetric problem has also been studied for
asymptotically cylindrical Alexandrov spaces with
nonnegative curvature \cite{AntPoz23}. None of these results, however,
establishes an isoperimetric foliation in the general
asymptotically cylindrical setting considered here.

This leads to the question whether the large-volume rigidity
of exact cylinders persists in asymptotically cylindrical
manifolds and, in particular, whether the end admits
an isoperimetric foliation. We consider complete one-ended Riemannian manifolds
that are $C^3$-asymptotically cylindrical
in the sense of \eqref{eq:as}. We prove that  sufficiently large isoperimetric hypersurfaces form a unique foliation of the end.

The proof is organized as follows. After recalling the notation and
standard preliminary results, Section~2 establishes upper and lower
bounds for the isoperimetric profile
(Lemmas~\ref{lem:ibound} and~\ref{lem:ilower}),
followed by uniform mean-curvature and connected component bounds
(Lemma~\ref{lem:mc} and Corollary~\ref{cor:bounds}).
The boundary-convergence criterion of Lemma~\ref{lem:l1h}
is then used in Proposition~\ref{prp:convs}, which establishes existence, connectedness, and regularity of large isoperimetric hypersurfaces, as well as their convergence, after translation, to a slice of the limiting cylinder. Finally, Section~3 proves the
main theorem (Theorem~\ref{th:fol}).

Let $(M^n,g)$ be a complete Riemannian manifold. For every Borel
$E\subset M$, we denote its volume by $\vv_g(E)=\hh_g^n(E)$. If $U\subset M$ is open, the perimeter of $E$ in $U$ is denoted by $\pp_g(E,U)$ and $\pp_g(E)$ whenever $U=M$. 
The isoperimetric profile of $(M,g)$ is defined by
\begin{equation}
\label{eq:ip}
I_g(v)=\inf\left\{\pp_g(E): E\subset M,\ \vv_g(E)=v\right\},
\qquad v>0.
\end{equation}
A finite perimeter set realizing the infimum in
\eqref{eq:ip} is called an isoperimetric region. Throughout the paper, we identify isoperimetric regions with their open representatives consisting of points of density one.

A complete Riemannian manifold $(M^n,g)$ has bounded geometry
if its sectional curvature is bounded and its injectivity
radius is bounded from below by a positive constant.
In this case, there exist constants $r_0,b_1,b_2,\ga>0$
such that, for every $x\in M$ and $0<r\le r_0$,

\begin{equation}
\label{eq:bg1}
b_1r^n
\le
\vv_g\bigl(B_g(x,r)\bigr)
\le
b_2r^n,
\end{equation}
and every finite perimeter set $F\subset M$ satisfies
\begin{equation}
\label{eq:bg2}
\pp_g\bigl(F,B_g(x,r)\bigr)
\ge
\ga\,
\min\left\{
\vv_g\bigl(F\cap B_g(x,r)\bigr),
\vv_g\bigl(F^c\cap B_g(x,r)\bigr)
\right\}^{\frac{n-1}{n}}.
\end{equation}

Let $(L^{n-1},\hat g)$ be a compact connected Riemannian manifold and set
\[
(M_\infty,g_\infty):=(L\times\rr,\hat g+dt^2).
\]
A complete Riemannian manifold $(M,g_0)$ with one end is
called asymptotically cylindrical if there exist a compact set
$M'\subset M$ and a diffeomorphism
\[
\psi:L\times(0,+\infty)\longrightarrow M\setminus M'
\]
such that
\begin{equation}
\label{eq:as}
\lim_{t\to+\infty}
\sum_{j=0}^{3}
\sup_{(x,s)\in L\times(t,+\infty)}
\left|
\nabla_\infty^j(\psi^*g_0-g_\infty)(x,s)
\right|_{g_\infty}
=0.
\end{equation}
Here $\nabla_\infty$ denotes the Levi-Civita connection of $g_\infty$.

The arguments in
\cite{nardulli2014generalized,Ritore2023} show that,
for every $v>0$ there exist isoperimetric regions
$E\subset M$ and $E_\infty\subset M_\infty$,
either of which may be empty, such that
\[
\vv_{g_0}(E)+\vv_{g_\infty}(E_\infty)=v,
\qquad
\pp_{g_0}(E)+\pp_{g_\infty}(E_\infty)=I_{g_0}(v).
\]
The set $E\cup E_\infty\subset M\cup M_\infty$
is called a generalized isoperimetric region.

The boundary of an isoperimetric region is smooth outside a singular set
of Hausdorff dimension at most $n-8$. Moreover, the connected components
of the regular part of the boundary of a generalized isoperimetric region
have the same constant mean curvature, with respect to the corresponding exterior unit normals \cite{MR1997594,MR2976521}.

\section{Large isoperimetric regions}
We first establish uniform upper and lower bounds for the isoperimetric profile at large volumes. These estimates are then used to obtain a uniform mean-curvature bound and, through the monotonicity formula, uniform control on the number of connected components of large generalized isoperimetric regions. We then prove existence and regularity of large isoperimetric regions and show that their boundaries converge, after translation, to a slice of the limiting cylinder.

\begin{lemma}
\label{lem:ibound}
Let $(M^n,g_0)$ be an asymptotically cylindrical manifold. Then
\[
\limsup_{v\to+\infty}I_{g_0}(v)\le \hh_{g_\infty}^{n-1}(L).
\]
\end{lemma}
\begin{proof}
For $t>0$, set
$
E_t:=M\setminus\psi\bigl(L\times[t,+\infty)\bigr).
$
Since
$
\vv_{g_0}(E_t)\to+\infty,
$
for every sufficiently large $v>0$ there exists
$t_v\to+\infty$ such that
$
\vv_{g_0}(E_{t_v})=v.
$
Moreover,
$
\ptl E_{t_v}=\psi\bigl(L\times\{t_v\}\bigr).
$
Hence, by the definition of the isoperimetric profile,
\[
I_{g_0}(v)
\le
\pp_{g_0}(E_{t_v})
=
\hh_{g_0}^{n-1}\bigl(\psi(L\times\{t_v\})\bigr).
\]
By \eqref{eq:as},
$
\hh_{g_0}^{n-1}\bigl(\psi(L\times\{t_v\})\bigr)
\to
\hh_{g_\infty}^{n-1}(L).
$
Letting $v\to+\infty$, the proof follows.
\end{proof}

The preceding upper bound has an immediate consequence
for generalized isoperimetric regions: only a bounded
amount of volume can lie in the limit cylinder.

\begin{remark}
\label{rem:gc}
Let $\{E_i\}_{i\in\nn}$ be generalized isoperimetric regions with
$\vv(E_i)\to+\infty$, and write
\[
E_i=E_i^0\cup E_i^\infty,
\qquad
E_i^0\subset M,\quad E_i^\infty\subset M_\infty.
\]
Then $\{\vv_{g_\infty}(E_i^\infty)\}_{i\in\nn}$ is bounded. Indeed,
otherwise, after passing to a non-relabeled subsequence, $E_i^\infty$ would be a slab for large
$i$ \cite[Theorem 7.19]{Ritore2023}, and hence
$
\pp_{g_\infty}(E_i^\infty)
=
2\hh_{g_\infty}^{n-1}(L),
$
contradicting Lemma~\ref{lem:ibound}. Consequently,
$\vv_{g_0}(E_i^0)\to+\infty$. Moreover, each $E_i^0$ is an
isoperimetric region in $M$ for its own volume.
\end{remark}

We next complement the upper bound with a uniform positive lower bound for the isoperimetric profile, which will be used in the mean-curvature estimate below.
\begin{lemma}
\label{lem:ilower}
Let $(M^n,g_0)$ be an asymptotically cylindrical Riemannian manifold. Then there exist constants $v_0>0$ and $a_1>0$ such that
\[
I_{g_0}(v)\ge a_1
\]
for every $v\ge v_0$.
\end{lemma}

\begin{proof}

By Lemma~\ref{lem:ibound}, there exists $a_2>0$ such that
$I_{g_0}(v)\le a_2$ for all sufficiently large $v$. Fix such a $v$
and $\eps >0$, and choose a finite perimeter set $F\subset M$
such that
\begin{equation}
\label{eq:ilower1}
\vv_{g_0}(F)=v,
\qquad
\pp_{g_0}(F)\le I_{g_0}(v)+\eps\le a_2+1.
\end{equation}

We first claim that there exists $p\in M$ such that
\begin{equation}
\label{eq:ilower2}
\vv_{g_0}\bigl(F\cap B_{g_0}(p,r_0)\bigr)
>
\frac14
\vv_{g_0}\bigl(B_{g_0}(p,r_0)\bigr).
\end{equation}
Otherwise, using \eqref{eq:bg1},
\eqref{eq:bg2}, and Tonelli's theorem as in the proof of \cite[ Lemma~3.22]{LeonardiRitoreVernadakis2022}, we obtain

\begin{align*}
\pp_{g_0}(F)
&\ge
\frac{1}{b_2r_0^n}
\int_M
\vv_{g_0}\bigl(B_{g_0}(y,r_0)\bigr)
\,d|D\chi_F|(y)
\\
&=
\frac{1}{b_2r_0^n}
\int_M\int_M
\chi_{B_{g_0}(y,r_0)}(x)
\,d\vv_{g_0}(x)\,d|D\chi_F|(y)
\\
&=
\frac{1}{b_2r_0^n}
\int_M\int_M
\chi_{B_{g_0}(y,r_0)}(x)
\,d|D\chi_F|(y)\,d\vv_{g_0}(x)
\\
&=
\frac{1}{b_2r_0^n}
\int_M\int_M
\chi_{B_{g_0}(x,r_0)}(y)
\,d|D\chi_F|(y)\,d\vv_{g_0}(x)
\\
&=
\frac{1}{b_2r_0^n}
\int_M
\pp_{g_0}\bigl(F,B_{g_0}(x,r_0)\bigr)
\,d\vv_{g_0}(x)
\\
&\ge
\frac{\ga}{b_2r_0^n}
\int_M
\vv_{g_0}\bigl(F\cap B_{g_0}(x,r_0)\bigr)^{\frac{n-1}{n}}
\,d\vv_{g_0}(x)
\\
&\ge
\frac{\ga}{b_2^{(n+1)/n}r_0^{n+1}}
\int_M
\vv_{g_0}\bigl(F\cap B_{g_0}(x,r_0)\bigr)
\,d\vv_{g_0}(x)
\\
&=
\frac{\ga}{b_2^{(n+1)/n}r_0^{n+1}}
\int_M\int_M
\chi_{F\cap B_{g_0}(x,r_0)}(y)
\,d\vv_{g_0}(y)\,d\vv_{g_0}(x)
\\
&=
\frac{\ga}{b_2^{(n+1)/n}r_0^{n+1}}
\int_M\int_M
\chi_F(y)\chi_{B_{g_0}(x,r_0)}(y)
\,d\vv_{g_0}(y)\,d\vv_{g_0}(x)
\\
&=
\frac{\ga}{b_2^{(n+1)/n}r_0^{n+1}}
\int_F
\vv_{g_0}\bigl(B_{g_0}(y,r_0)\bigr)
\,d\vv_{g_0}(y)
\\
&\ge
\frac{\ga b_1}{b_2^{(n+1)/n}r_0}
\vv_{g_0}(F).
\end{align*}

Combining this with \eqref{eq:ilower1}, we obtain
$
a_2+1
\ge
\frac{\ga b_1}{b_2^{(n+1)/n}r_0}\,v,
$
which is impossible for all sufficiently large $v$. This proves
\eqref{eq:ilower2}. Choose $q\in M$ such that
\[
\vv_{g_0}\bigl(F\cap B_{g_0}(q,r_0)\bigr)
<
\frac18\vv_{g_0}\bigl(B_{g_0}(q,r_0)\bigr).
\]
Since the function
\[
x\longmapsto
\frac{\vv_{g_0}\bigl(F\cap B_{g_0}(x,r_0)\bigr)}
{\vv_{g_0}\bigl(B_{g_0}(x,r_0)\bigr)}
\]
is continuous, the connectedness of $M$ yields a point $z\in M$ such that
\[
\vv_{g_0}\bigl(F\cap B_{g_0}(z,r_0)\bigr)
=
\frac14\vv_{g_0}\bigl(B_{g_0}(z,r_0)\bigr)
\ge \frac{b_1r_0^n}{4}.
\]
Therefore, by the relative isoperimetric inequality,
\[
\begin{split}
\pp_{g_0}(F)
\ge
\pp_{g_0}\bigl(F,B_{g_0}(z,r_0)\bigr)
\ge
\ga
\left(
\frac{b_1r_0^n}{4}
\right)^{\frac{n-1}{n}}.
\end{split}
\]
Set
$
a_1:=
\ga
\left(
\frac{b_1r_0^n}{4}
\right)^{\frac{n-1}{n}}
>0.
$
The conclusion follows from \eqref{eq:ilower1}
by letting $\eps\downarrow0$.
\end{proof}

The following lemma establishes a uniform mean-curvature bound for large generalized isoperimetric regions.

\begin{lemma}
\label{lem:mc}
Let $(M^n,g_0)$ be as in
Lemma~\ref{lem:ilower}. Then there exist constants
$v_*>0$ and $d>0$ such that, for every generalized isoperimetric region
$E=E^0\cup E^\infty\subset M\cup M_\infty$ of volume $v\ge v_*$,
the common constant mean curvature $H_E$ of its regular boundary
components, computed with respect to the corresponding exterior
unit normals, satisfies
\[
|H_E|\le d.
\]
\end{lemma}

\begin{proof}
Fix $b\ge0$ such that
$\ric_{g_0}\ge -b g_0$ and
$\ric_{g_\infty}\ge -b g_\infty$. By Lemmas~\ref{lem:ilower} and~\ref{lem:ibound}, there exist $v_0>0$ and $a_1,a_2>0$ such that
\begin{equation}
\label{eq:mc1}
a_1\le I_{g_0}(v)\le a_2
\end{equation}
for every $v\ge v_0$. Applying the second-variation argument of \cite{Bayle2004} to generalized isoperimetric regions, we obtain
\[
D^2Y(v)
\le
\frac{nb}{n-1}
Y(v)^{-\frac{n-2}{n}} \quad\text{in the sense of upper second derivatives},
\]
where $Y(v):=I_{g_0}(v)^{\frac{n}{n-1}}$. Hence
\[
D^2Y(v)
\le
\frac{nb}{n-1}
a_1^{-\frac{n-2}{n-1}}
=:c_0\quad\text{for every}\quad v\ge v_0.
\]
Thus
\[
v\mapsto
Y(v)-\frac{c_0}{2}v^2\quad\text{is concave on}\quad [v_0,\infty).
\]
Fix $\de>0$. For every $v\ge v_0+\de$, the left secant
inequality gives
\[
Y'_-(v)-c_0v
\le
\frac{
Y(v)-Y(v-\de)
}{\de}
-
\frac{c_0}{2\de}
\left(
v^2-(v-\de)^2
\right).
\]

Hence
\[
\begin{split}
Y'_-(v)
\le
\frac{Y(v)-Y(v-\de)}{\de}
+\frac{c_0\de}{2}
\le
\frac{a_2^{\frac{n}{n-1}}}{\de}
+\frac{c_0\de}{2}.
\end{split}
\]
The one-sided chain rule and \eqref{eq:mc1} yield
\[
(I_{g_0})'_-(v)
\le
\frac{n-1}{n}
a_1^{-\frac1{n-1}} \Big(\frac{a_2^{\frac{n}{n-1}}}{\de}
+\frac{c_0\de}{2} \Big) := d
\]
Similarly, using the right secant inequality, we find
\[
(I_{g_0})'_+(v)
\ge
-d.
\]
Finally, for any such generalized isoperimetric region
$E$, the first variation inequalities give
\[
(I_{g_0})'_+(v)\le H_E\le(I_{g_0})'_-(v).
\]
Consequently,
\[
|H_E| \le d
\]
for every sufficiently large $v$. This completes the proof.
\end{proof}

\begin{corollary}
\label{cor:bounds}
Let $M$ be an asymptotically cylindrical Riemannian
manifold and let $E_i=E_i^0\cup E_i^\infty$ be a
sequence of generalized isoperimetric regions
with volumes $v_i\to+\infty$. Then, for
sufficiently large $i$,
\begin{itemize}
\item[(i)] The number of connected components
of $E_i$ is uniformly bounded.
\item[(ii)] There exist connected components $C_i$ of $E_i^0$
such that $\vv_{g_0}(C_i)\to+\infty$.
\end{itemize}
\end{corollary}

\begin{proof}
Let $a_i$ denote the number of connected components
of $E_i$. By Lemma~\ref{lem:mc} and the
monotonicity formula \cite[Theorem~17.6]{simon}, there exist $c,\rho_0>0$,
independent of $i$, such that, for every connected
component $S$ of $\ptl E_i$,
\begin{equation}
\label{eq:bounds1}
\hh^{n-1}\bigl(S\cap B(x,\rho)\bigr)
\ge c\rho^{n-1},
\qquad x\in S,\quad 0<\rho\le\rho_0.
\end{equation}
Fix $0<\rho\le\rho_0$. Then
$\pp(C)\ge c\rho^{n-1}$
for every connected component $C$ of $E_i$. Hence
\[
a_i c\rho^{n-1}
\le \sum_C\pp(C)
=\pp_{g_0}(E_i^0)+\pp_{g_\infty}(E_i^\infty)
=I_{g_0}(v_i).
\]
By Lemma~\ref{lem:ibound}, the right-hand
side is uniformly bounded for sufficiently
large $i$. Thus $a_i$ is bounded,
proving (i).

Finally, Remark~\ref{rem:gc}
gives
\[
\vv_{g_0}(E_i^0)\to+\infty.
\]
Since the number of connected components
of $E_i^0$ is uniformly bounded, we may
choose a component $C_i\subset E_i^0$
such that
\[
\vv_{g_0}(C_i)\to+\infty.
\]
This proves (ii).
\end{proof}

The following lemma uses uniform perimeter-density
estimates to control the location of boundary points under
$L^1$ convergence. It will allow us to exclude
boundary points near an auxiliary cutting slice
in the proof of the following proposition.

\begin{lemma}
\label{lem:l1h}
Let $N^n$ be a Riemannian manifold and
$\{E_i\}_{i\in\nn}\subset N$. Assume that
$E_i\to E$ in the $L^1$ topology and
$\pp(E_i)\to\pp(E)<+\infty$.
Moreover, let $\Sg_i\subset\ptl E_i$
and suppose that there exist $c,\rho_0>0$,
independent of $i$, such that, for
every $x\in\Sg_i$ and every $0<\rho\le \rho_0$,
\[
\pp(E_i,B(x,\rho))\ge c\rho^{n-1}.
\]
Then
\[
\sup_{x\in\Sg_i}d(x,\ptl E)\to0.
\]
\end{lemma}

\begin{proof}
For $\eps>0$, set
\[
U_\eps
=\{x\in N:d(x,\ptl E)<\eps\},
\qquad
V_\eps
=\{x\in N:d(x,\ptl E)>\eps\}.
\]
Since $\pp(E,U_\eps)=\pp(E)$, by the hypothesis  and the
lower semicontinuity of the perimeter we have $\pp(E_i,V_\eps)\to 0$.

If the conclusion fails, there exist $\de>0$
and, after passing to a subsequence,
$x_i\in\Sg_i$ such that
$d(x_i,\ptl E)\ge 2\de$.
Choose $0<\rho<\min\{\de,\rho_0\}$.
Then $B(x_i,\rho)\subset V_\de$, and hence
\[
\pp(E_i,V_\de)
\ge\pp(E_i,B(x_i,\rho))
\ge c\rho^{n-1},
\]
a contradiction.
\end{proof}

We now use the preceding estimates to study
the asymptotic structure of large isoperimetric regions.
For $s\in\rr$, let
$\tau_s:L\times\rr\to L\times\rr$
denote the translation
$\tau_s(x,t)=(x,t+s)$. We also denote by $\pi_2:L\times \rr\to\rr$ the projection onto the second factor.

\begin{proposition}
\label{prp:convs}
Let $M^n$ be an asymptotically cylindrical manifold. For
sufficiently large volumes isoperimetric regions exist. Moreover, their boundaries are
connected $C^3$ hypersurfaces.

Furthermore, if $\{E_i\}_{i\in\nn}$ is a sequence of isoperimetric regions with
$
\vv_{g_0}(E_i)\to+\infty,
$
then, after passing to a subsequence, there exist $t_i\to+\infty$ and
$t_0>0$ such that
\[
\tau_{-t_i}\circ\psi^{-1}(\ptl E_i)
\to
L\times\{t_0\}
\]
in the $C^3$ topology.
\end{proposition}

\begin{proof}
Let $v_i\to+\infty$ and let $\{E_i\}_{i\in\nn}$ be a sequence of
generalized isoperimetric regions of volumes $v_i$. Write
$E_i=E_i^0\cup E_i^\infty$. By Remark~\ref{rem:gc},
$\vv_{g_0}(E_i^0)\to+\infty$. By Corollary~\ref{cor:bounds}(ii), there exists a connected component $C_i$ of $E_i^0$ such that $\vv_{g_0}(C_i)\to+\infty$. Choose $t_i\uparrow+\infty$ and define
\begin{equation}
\label{eq:convs1}
F_i=\psi(L\times[t_i,+\infty))\cap C_i\quad\text{by}\quad \vv_{g_0}\bigl(\psi(L\times[t_i,+\infty))\cap C_i\bigr)=v,
\end{equation}
where $v$ is sufficiently large so that the isoperimetric regions of
volume $v$ in $M_\infty$ are slabs \cite[Theorem 7.19]{Ritore2023}. By definition of $F_i$, Lemma~\ref{lem:ibound}, and
\eqref{eq:as}, for large $i\in\nn$,
\[
\pp_{g_0}(F_i)
\le
\pp_{g_0}(E_i^0)
+
\hh_{g_0}^{n-1}\bigl(\psi(L\times\{t_i\})\bigr)
\le
4\hh_{g_\infty}^{n-1}(L).
\]

Hence $\{\pp_{g_0}(F_i)\}_{i\in\nn}$ is bounded for large $i$. Let
$\Om_i=\tau_{-t_i}\circ\psi^{-1}(F_i)$. According to
\eqref{eq:as},
\begin{equation}
\label{eq:convs2}
\tau_{t_i}^*\psi^*g_0 \to g_\infty,\quad\text{in the}\quad C^3\quad\text{topology}.
\end{equation}
Thus
$\{\pp_{g_\infty}(\Om_i)\}_{i\in\nn}$ is bounded for large $i\in\nn$.

Suppose that $\{\Om_i\}$ is not uniformly
$d_{g_\infty}$-bounded. By the connectedness of
$C_i$ and the construction of $F_i$, after passing
to a subsequence, we may choose $m_i\to+\infty$
points $x_{i,1},\ldots,x_{i,m_i}\in F_i$ and pairwise
disjoint balls $B_{g_0}(x_{i,j},2\rho)$ so that $B_{g_0}(x_{i,j},\rho)$ is either contained
in $F_i$ or intersects $\ptl E_i^0$.
By \eqref{eq:bg1} and
\eqref{eq:bounds1}, respectively,
\[
\vv_{g_0}\bigl(F_i\cap B_{g_0}(x_{i,j},\rho)\bigr)
\ge b_1\rho^n
\qquad\text{or}\qquad
\pp_{g_0}\bigl(F_i,B_{g_0}(x_{i,j},2\rho)\bigr)
\ge c\rho^{n-1}.
\]
Hence,  either $\vv_{g_0}(F_i)$ or
$\pp_{g_0}(E_i^0)$ is unbounded, contradicting
\eqref{eq:convs1}  and Lemma~\ref{lem:ibound}.

 Consequently, after passing to a
subsequence, there exists $\Om\subset M_\infty$ such that
\begin{equation}
\label{eq:convs3}
\Om_i\to\Om \quad\text{in}\quad
L^1(M_\infty,g_\infty) \quad\text{and}\quad \pp_{g_\infty}(\Om)
\le
\liminf_{i\to+\infty}\pp_{g_\infty}(\Om_i).
\end{equation}
Summarizing, we get
\begin{equation}
\label{eq:convs4}
\begin{split}
2\hh_{g_\infty}^{n-1}(L)
&=
I_{g_\infty}(v)
\le
\pp_{g_\infty}(\Om)
\le
\liminf_{i\to+\infty}\pp_{g_\infty}(\Om_i)
\\
&\le
\limsup_{i\to+\infty}\pp_{g_\infty}(\Om_i)
=
\limsup_{i\to+\infty}
\pp_{\tau_{t_i}^*\psi^*g_0}(\Om_i)
\\
&=
\limsup_{i\to+\infty}\pp_{g_0}(F_i)
\le
\limsup_{i\to+\infty}\pp_{g_0}(E_i^0)
+
\hh_{g_\infty}^{n-1}(L)
\\
&\le
\limsup_{i\to+\infty}I_{g_0}(v_i)
+
\hh_{g_\infty}^{n-1}(L)
\le
2\hh_{g_\infty}^{n-1}(L).
\end{split}
\end{equation}
Hence
\[
\pp_{g_\infty}(\Om)
=
I_{g_\infty}(v)
=
2\hh_{g_\infty}^{n-1}(L).
\]
The classification of large isoperimetric
regions in $M_\infty$ \cite[Theorem 7.19]{Ritore2023}, together with Lemma \ref{lem:ibound}, gives $\Om=L\times[0,t_0]$ for some $t_0>0$. 

We now focus on the convergence of the boundaries
near the upper slice of the limiting slab.
 Let \[\Sg_i=\ptl\Om_i\cap L\times\left(\frac{t_0}{2},+\infty\right).\] By \eqref{eq:bounds1} and
\eqref{eq:convs2}, for all sufficiently large $i$,
\[
\pp_{g_\infty}(\Om_i,B_{g_\infty}(x,\rho))
\ge \frac{c}{2}\rho^{n-1},
\qquad
x\in\Sg_i,\quad
0<\rho\le
\min\left\{\frac{\rho_0}{2},\frac{t_0}{8}\right\}.
\]
Moreover, \eqref{eq:convs4} implies
\[
\pp_{g_\infty}(\Om_i)
\longrightarrow \pp_{g_\infty}(\Om).
\]
Hence, by \eqref{eq:convs3} and
Lemma~\ref{lem:l1h},
\[
\sup_{x\in\Sg_i}
d_{g_\infty}(x,L\times\{t_0\})\to0.
\]
Thus, for sufficiently large $i$,
$\Sg_i$ has no boundary arising from
the restriction at $t=t_0/2$. According to Lemma~\ref{lem:mc}, the $\tau_{t_i}^*\psi^*g_0$--mean curvature of
 $\Sg_i$ is uniformly bounded. Applying Allard's regularity theorem, we obtain
\[
\Sg_i \longrightarrow L\times\{t_0\}
\qquad\text{in } C^{1,\alpha}.
\]
By \eqref{eq:convs2}, uniform Schauder estimates
\cite[Chapter~6]{MR1814364} for the constant mean curvature
equation yield convergence in the $C^3$ topology.

To finish the proof, suppose that $\ptl E_i$ has a
connected component $S_i$ different from
$\psi\circ\tau_{t_i}(\Sg_i)$. By \eqref{eq:bounds1},
\[
\hh^{n-1}(S_i)\ge c\rho^{n-1}.
\]
By the preceding convergence,
\[
\liminf_{i\to+\infty}I_{g_0}(v_i)
\ge
\hh_{g_\infty}^{n-1}(L)+c\rho^{n-1},
\]
contradicting Lemma~\ref{lem:ibound}.

\end{proof}

\section{The foliation}

We now establish the main theorem by combining Proposition \ref{prp:convs} with a perturbative construction. We begin by localizing the problem near a reference slice of the limiting cylinder.

Set
\[
N:=L\times(-1,1),\qquad L_0:=L\times\{0\},
\]
and let $\G$ denote the space of $C^3$ Riemannian
metrics on $N$. For $g\in\G$, $t\in(-1,1)$, and
$u\in C^{2,\alpha}(L_0)$, let
\[
\graph(t+u):=\{(x,t+u(x)):x\in L_0\}\subset N,
\]
and denote by $H(g,t,u)$ the mean curvature of $\graph(t+u)$ with
respect to $g$. Let
\[
C_\perp^{k,\alpha}(L_0)
=
\left\{
u\in C^{k,\alpha}(L_0):
\int_{L_0}u\,d\hh_{\hat g}^{n-1}=0
\right\},
\qquad
k=0,1,2.
\]

\begin{theorem}
\label{th:fol}
Let $M$ be an asymptotically cylindrical Riemannian manifold. Then the isoperimetric hypersurfaces bounding regions of sufficiently large volume form a unique foliation outside a compact set.
\end{theorem}

\begin{proof}
Following \cite{Ambrozio2015}, consider the map
\[
\Phi:
\bigl(\G\times(-1,1)\bigr)
\times C_\perp^{2,\alpha}(L_0)
\longrightarrow
C_\perp^{0,\alpha}(L_0)
\]
defined by
\begin{equation}
\label{eq:fol1}
\Phi(g,t,u)
=
H(g,t,u)
-
\frac{1}{\hh_{\hat g}^{n-1}(L_0)}
\int_{L_0}H(g,t,u)\,d\hh_{\hat g}^{n-1}.
\end{equation}

Denote by $D_2\Phi$ the partial derivative with respect to the factor
$C_\perp^{2,\alpha}(L_0)$. Observe that
\[
\ric_{g_\infty}(\nu,\nu)=0
\quad\text{and}\quad
\sg_{g_\infty}=0,
\]
where $\nu$ is the $g_\infty$-unit normal to $L_0$,  
$\ric_{g_\infty}$ is the Ricci tensor, and $\sg_{g_\infty}$ is the second fundamental form of $L_0$,  with respect to $ g_\infty$. Hence, by Stokes'
Theorem,
\begin{equation*}
\begin{aligned}
D_2\Phi(g_\infty,0,0)[u]
={}&
-\Delta^{\hat g}u
-\bigl(
\ric_{g_\infty}(\nu,\nu)
+|\sg_{g_\infty}|^2
\bigr)u
\\
&\quad
+\frac{1}{\hh_{\hat g}^{n-1}(L_0)}
\int_{L_0}
\left(
\Delta^{\hat g}u
+
\bigl(
\ric_{g_\infty}(\nu,\nu)
+|\sg_{g_\infty}|^2
\bigr)u
\right)
\,d\hh_{\hat g}^{n-1}
\\
={}&
-\Delta^{\hat g}u.
\end{aligned}
\end{equation*}
This is an isomorphism from
$C_\perp^{2,\alpha}(L_0)$ onto
$C_\perp^{0,\alpha}(L_0)$. By the Implicit Function Theorem, there exist
$\eps_1,\eps_2,\eps_3>0$ and a unique $C^1$ map
\[
\varphi:
\left\{
g\in\G:
\norm{g-g_\infty}_{\G}<\eps_1
\right\}
\times(-\eps_2,\eps_2)
\longrightarrow
C_\perp^{2,\alpha}(L_0)
\]
such that
$\norm{\varphi(g,t)}_{C^{2,\alpha}(L_0)}<\eps_3$ and
\begin{equation}
\label{eq:fol2}
\Phi(g,t,\varphi(g,t))=0.
\end{equation}

By \eqref{eq:fol1}, the graph determined by $\varphi(g,t)$ has constant
mean curvature with respect to $g$. Since every slice
$L\times\{t\}$ has constant mean curvature with respect to $g_\infty$,
the uniqueness in \eqref{eq:fol2} gives
$\varphi(g_\infty,t)=0$. Hence
\[
\frac{\ptl}{\ptl t}
\bigl(t+\varphi(g_\infty,t)\bigr)=1.
\]
Since $\varphi$ is $C^1$, after decreasing $\eps_1$ and $\eps_2$, if
necessary, we obtain
\[
\frac{\ptl}{\ptl t}
\bigl(t+\varphi(g,t)\bigr)>0.
\]
Consequently, for fixed $g$,
\begin{equation}
\label{eq:fol3}
t_1<t_2
\quad\text{implies}\quad
t_1+\varphi(g,t_1)
<
t_2+\varphi(g,t_2).
\end{equation}

Since isoperimetric regions exist for every sufficiently large volume by Proposition~\ref{prp:convs}, it suffices to show that distinct large-volume isoperimetric hypersurfaces are disjoint. Indeed, by the resulting nesting and the $C^3$ convergence in Proposition~\ref{prp:convs}, the graph functions depend continuously on the enclosed volume in the $C^0$ topology. Suppose, by contradiction, that there exist sequences of
distinct intersecting isoperimetric hypersurfaces
$\Sg_i$ and $\widetilde{\Sg}_i$, enclosing volumes
tending to infinity. Choose
\[
x_i\in\Sg_i\cap\widetilde{\Sg}_i,
\qquad
r_i=\pi_2\bigl(\psi^{-1}(x_i)\bigr).
\]

By Proposition~\ref{prp:convs}, $r_i\to+\infty$,
and, after translation by $-r_i$, both hypersurfaces
are small $g_\infty$ - normal graphs over $L_0$ in the $C^3$ topology.
Moreover, due to \eqref{eq:as},
\[
(\psi\circ\tau_{r_i})^*g_0
\longrightarrow g_\infty
\quad\text{in }C^3.
\]

Let $s_i$ and $\widetilde{s}_i$ denote the
$\hh_{\hat g}^{n-1}$ - means of their $g_\infty$ - graph functions. Since both hypersurfaces
have $\tau_{r_i}^*\psi^*g_0$ - constant mean curvature, the uniqueness in the
Implicit Function Theorem identifies their $\hh_{\hat g}^{n-1}$ - mean-zero
graph functions with $\varphi(\tau_{r_i}^*\psi^*g_0,s_i)$ and
$\varphi(\tau_{r_i}^*\psi^*g_0,\widetilde{s}_i)$, respectively.

If $s_i=\widetilde{s}_i$, the hypersurfaces coincide,
a contradiction. Otherwise, \eqref{eq:fol3} implies
that they are disjoint, again a contradiction, completing the proof.
\end{proof}

\bibliography{cyl}

\end{document}